\documentclass[11pt]{amsart}

\usepackage[T1]{fontenc}
\usepackage[utf8]{inputenc}
\usepackage{lmodern}
\usepackage{amsmath,amssymb,amsthm}
\usepackage{booktabs,microtype,xcolor}
\usepackage{xurl}
\usepackage[
  colorlinks=true,
  linkcolor=blue!60!black,
  citecolor=blue!60!black,
  urlcolor=blue!60!black,
  pdfauthor={Dominic Bunnett}
]{hyperref}

\newcommand{\PP}{\mathbb P}
\newcommand{\Q}{\mathbb Q}
\newcommand{\C}{\mathbb C}
\newcommand{\G}{\mathbb G_m}
\newcommand{\IC}{\mathrm{IC}}
\newcommand{\IH}{\mathrm{IH}}
\newcommand{\GIT}{\mathbin{/\mkern-6mu/}}
\newtheorem{theorem}{Theorem}[section]
\newtheorem{lemma}[theorem]{Lemma}
\newtheorem{proposition}[theorem]{Proposition}
\newtheorem{corollary}[theorem]{Corollary}
\newtheorem{remark}[theorem]{Remark}
\numberwithin{equation}{section}
\title[Cohomology of degree-one del Pezzo moduli]{Cohomology of GIT and K-moduli spaces of degree-one del Pezzo surfaces}
\author{Dominic Bunnett}
\address{Institut f\"ur Mathematik, Technische Universit\"at Berlin,
Stra\ss e des 17. Juni 136, 10623 Berlin, Germany}
\email{bunnett@tu-berlin.de}
\urladdr{https://dombunnett.github.io/}
\subjclass[2020]{Primary 14F43.\newline Secondary 14J10, 14L24, 14J45}
\date{27 December 2026}
\hypersetup{pdftitle={Cohomology of GIT and K-moduli spaces of degree-one del Pezzo surfaces},pdfauthor={Dominic Bunnett}}
\begin{document}
\begin{abstract}
We compute the rational intersection Betti numbers of the GIT and K-moduli spaces of degree-one del Pezzo surfaces.
Their intersection Euler characteristics are $14$ and $24$, respectively.
We give a reductive presentation of the GIT moduli problem and describe the exceptional divisor of the wall crossing at $c=1/3$.
All ten additional intersection cohomology classes arise over a single point of the GIT quotient.
We also present Kirwan.jl, a package for OSCAR implementing Kirwan's method for tuples of binary forms.
\end{abstract}

\maketitle

\section{Introduction}
A smooth del Pezzo surface $S$ of degree one is a sextic hypersurface in $\PP(1,1,2,3)$ with equation
\[
 w^2=z^3+f_4(x,y)z+f_6(x,y),
\]
where $f_i$ is a binary form of degree $i$.
Blowing up the base point of the anticanonical pencil gives a rational elliptic surface with section \cite[\S2.2]{AB}.
Miranda \cite{Miranda} constructed the GIT moduli space of Weierstrass models of rational elliptic surfaces as the quotient
\[
 W=\PP(2^5,3^7)\GIT\mathrm{SL}_2,
\]
where the coefficients of $f_4$ and $f_6$ have weights two and three respectively.

Projection onto the first three coordinates expresses $S$ as a double cover of the quadric cone $C=\PP(1,1,2)$ branched at the vertex and along the genus-four curve $D$ defined by $z^3+f_4z+f_6=0$.
For $1/6<c<1/3$, the K-moduli space of pairs $(C,cD)$ and their K-polystable degenerations is isomorphic to $W$ \cite[Proposition~7.11]{ADLLZ}.
For $c=1/2$, the double cover construction identifies the K-moduli space $M$ of degree-one del Pezzo surfaces \cite{OSS} with the corresponding K-moduli space of pairs \cite[Proposition~7.12]{ADLLZ}.
The purpose of this paper is to compute the intersection cohomology of both moduli spaces.

\pagebreak[3]
\begin{theorem}\label{main}
The two compactifications $W$ and $M$ of the moduli space of smooth del Pezzo surfaces of degree one have the following rational intersection Betti numbers.
\begin{center}
\normalfont
\begin{tabular}{lrrrrrrrrr}
\toprule
Degree &0&2&4&6&8&10&12&14&16\\
\midrule
$W$ &1&1&2&2&2&2&2&1&1\\
$M$ &1&2&3&4&4&4&3&2&1\\
\bottomrule
\end{tabular}
\end{center}
All odd intersection Betti numbers vanish.
\end{theorem}

The automorphism group of $C$ is non-reductive.
Building on \cite{BunThesis,Bun}, we give a reductive presentation of the semistable quotient stack of sextics on $C$ for a suitable linearisation.
More generally, Theorem~\ref{thm:slice} applies to hypersurfaces of degree $mb$ in $\PP(1^n,b)$.
In the case of sextics on $C$, the resulting GIT quotient is precisely $W$.

We compute the intersection cohomology of $W$ using Kirwan's partial desingularisation $\pi:K\to W$ \cite{Kirwan,Kirwan86}.
Varying the coefficient of $D$, Ascher--DeVleming--Luo--Liu--Zhao \cite[Theorem~1.3]{ADLLZ}, following Odaka--Spotti--Sun \cite[\S5.3]{OSS}, obtain a factorisation
\[
 W\xleftarrow{\ g\ }Y\xrightarrow{\ f\ }M.
\]
At $c=1/3$ the morphism $g$ contracts a divisor to the point $p\in W$ corresponding to a double conic and a transverse conic.
We describe this divisor as a GIT quotient in Proposition~\ref{divisor}.
The small contraction $f$ preserves intersection cohomology.

In both calculations we take invariants under the involution exchanging the roots of a binary quadratic.
The ten additional classes arise over $p$ and their degrees are determined by the fibre of $\pi$ over the same point.
Throughout, we write
\[
 P_X(q)=\sum_j\dim H^{2j}(X,\Q)q^j,\qquad
 IP_X(q)=\sum_j\dim\IH^{2j}(X,\Q)q^j.
\]
With this notation we obtain
\[
 IP_M(q)-IP_W(q)=qP_{\pi^{-1}(p)}(q).
\]
The factor $q$ arises from an additional direction fixed by the residual torus in the normal form for the exceptional divisor of $g$.

Our calculation follows the work of Kirwan on hypersurfaces \cite{Hyp} and Kirwan and Lee on K3 surfaces of degree two \cite{KL,KLII}.
Related calculations include cubic threefolds \cite{CGHL} and Enriques surfaces \cite{Fortuna}.
For plane quartics, the intersection Betti numbers of the GIT quotient were computed by Kirwan \cite[(1.5)]{Hyp} and V\'asquez Aquino \cite{VA}.
More recently, Ascher and Lee \cite{AL} computed the rational Chow and cohomology rings of the GIT and K-moduli stacks of plane quartics, as well as the intersection Betti numbers of both good moduli spaces \cite[Theorem~7.6]{AL}.
It would be interesting to determine the Chow and cohomology rings of the corresponding moduli stacks in degree one.

We also compute the rational Betti numbers of the semistable quotient stack in Corollary~\ref{stackseries}.
We have implemented Kirwan's method for representations of $\mathrm{SL}_2$ arising from tuples of binary forms in \href{https://github.com/dombunnett/Kirwan.jl}{\texttt{Kirwan.jl}}, a Julia package based on OSCAR~\cite{OSCARbook,OSCAR}.
We illustrate its use by reproducing the calculations of this paper.

\smallskip
\noindent\textit{AI Disclosure.}
I used Claude Opus 5.5 to develop the implementation from old existing code written by me.
I also used ChatGPT Astra 6.2 to review the manuscript.
In several places it also suggested improvements to arguments which I used.
I have checked all the arguments and take full responsibility for the content.

\section{The GIT quotient and its intersection cohomology}

We work over $\C$ and take cohomology with rational coefficients.

\subsection{A reductive presentation}
Let $n,b,m\geq2$ and let $S=\C[x_1,\ldots,x_n]$ with its standard grading.
The Cox ring of $\PP(1^n,b)$ is $S[z]$, where $\deg z=b$.
Let $X$ denote the projective space of hypersurfaces of degree $mb$.
An element of $X$ is given by an equation
\[
 F=cz^m+\sum_{j=1}^m a_jz^{m-j},\qquad a_j\in S_{jb}.
\]
Since every automorphism preserves the ample generator of the class group, Cox's description of automorphisms \cite[Theorem~4.2]{Cox}, \cite[Proposition~4.3]{CoxErr} gives
\[
 G=\operatorname{Aut}(\PP(1^n,b))=U\rtimes R,\qquad
 R=(\mathrm{GL}_n\times\G)/\{(sI,s^b):s\in\G\}.
\]
The unipotent radical $U=(S_b,+)$ acts by translations $z\mapsto z+h(x)$.
We write substitutions as right actions.
On $X^0=\{c\ne0\}$ each $U$-orbit meets the hyperplane $a_1=0$ in precisely one point.
Indeed,
\[
 \frac1c F\left(x,z-\frac{a_1}{mc}\right)
 =z^m+\sum_{j=2}^m f_jz^{m-j}.
\]
The induced action of $R$ on $V=\bigoplus_{j=2}^m S_{jb}$ is given by
\[
 f_j(x)\longmapsto t^{-j}f_j(Ax),\qquad (A,t)\in\mathrm{GL}_n\times\G.
\]

Let $\chi(A,t)=(\det A)^b t^{-n}$ be the character of $R$ extended trivially over $U$.
We use the convention that semi-invariants of character $\chi$ satisfy $P(v\cdot g)=\chi(g)P(v)$.

\begin{theorem}\label{thm:slice}
Let $0<r<N$ be integers with $n\mid r$.
Twist the $G$-linearisation of $\mathcal O_X(N)$ fixing $c^N$ by $\chi^{r/n}$.
Then the slice induces isomorphisms
\[
 [X^{\mathrm{ss}}/G]\simeq[V^{\mathrm{ss}}_\chi/R],
 \qquad [X^{\mathrm{s}}/G]\simeq[V^{\mathrm{s}}_\chi/R].
\]
The common projective quotient is $\operatorname{Proj}\C[V]^{\mathrm{SL}_n}$, with weight $j$ on the coefficients of $f_j$.
\end{theorem}

\begin{proof}
The translation coordinate $a_1/(mc)$ and the coefficients $f_j$ identify $X^0$ equivariantly with $U\times V$, where $U$ acts by translation on the first factor and $R$ acts on it by $h(x)\mapsto t^{-1}h(Ax)$.
Thus $[X^0/G]\simeq[V/R]$.

Dividing an invariant section of $\mathcal O_X(N\ell)$ by $c^{N\ell}$ gives a semi-invariant on $V$ of character $\chi^{r\ell/n}$, equivalently an $\mathrm{SL}_n$-invariant polynomial $P(f)$ of weight $r\ell$.
Conversely, since $D_j=c^jf_j$ is polynomial in the original coefficients,
\[
 c^{N\ell}P(f)=c^{(N-r)\ell}P(D_2,\ldots,D_m)
\]
extends to $X$ and vanishes on $c=0$ for $\ell>0$.
Hence the invariant section ring is the $r$-th Veronese of $\C[V]^{\mathrm{SL}_n}$.

Taking powers preserves nonvanishing, so $X^{\mathrm{ss}}=U\times V^{\mathrm{ss}}_\chi$.
On each invariant affine chart the quotient by $U$ is a trivial principal bundle, and corresponding orbits are closed simultaneously and have isomorphic stabilisers.
This proves the assertion for the stable loci as well.

Both loci are therefore independent of $r/N$ for $0<r/N<1$.
For the left action by inverse substitution the grading torus has weight one on $U$ and the two lowest weights on equations after the rational twist are $-r/N$ and $1-r/N$.
Thus the linearisation is well-adapted for $0<r/N\ll1$ (cf.~\cite{Bun}).
\end{proof}

\begin{remark}
The equivariant product above works over any algebraically closed field in which $m$ is invertible.
In particular it gives a candidate for the non-reductive quotient in positive characteristic.
We leave the comparison with stability in that setting to future work.
\end{remark}

\begin{remark}
A similar construction applies to hypersurfaces of degree $ab$ in $\PP(1^n,a,b)$, where $1<a<b$ and $(a,b)=1$.
On the open set where the coefficients of $z^a$ and $y^b$ are both nonzero, one successively eliminates the coefficients of $z^{a-1}$ and $y^{b-1}$ by translations of $z$ and $y$ respectively.
Normalising the coefficients of $z^a$ and $y^b$ leaves a reductive action of $\mathrm{GL}_n$.
The details are more involved and we omit them.
In particular, starting with the non-reductive GIT problem for sextics in $\PP(1,1,2,3)$, we recover the stack $\mathcal W$ of \S\ref{sec:normal-rep} after rigidifying by the deck involution.
\end{remark}

\subsection{The GIT quotient and the normal representation}\label{sec:normal-rep}
Taking $n=b=2$ and $m=3$ in Theorem~\ref{thm:slice}, the slice consists of pairs of binary forms $(A,B)\in S_4\oplus S_6$, where $S=\C[x,y]$, corresponding to equations
\[
 z^3+Az+B=0.
\]
The homomorphism
\[
 (g,t)\longmapsto ([g],\det(g)/t)
\]
identifies $R$ with $\mathrm{PGL}_2\times\G$, which we now denote by $G$.
Since $-I$ acts trivially on both forms, the $\mathrm{SL}_2$-action in the introduction factors through $\mathrm{PGL}_2$.
On $S_{2k}$ the induced action is binary substitution twisted by $\det^{-k}$, and $\G$ acts with weight $k$.
Thus the quotient stack of semistable sextics on $\PP(1,1,2)$ is
\[
 \mathcal W=[(S_4\oplus S_6)^{\mathrm{ss}}/G]
\]
with good moduli space $W$.

By Miranda \cite[Proposition~5.1]{Miranda}, a pair $(A,B)$ is semistable (respectively stable) if and only if there is no $u\in\PP^1$ such that
\[
 \operatorname{ord}_u A>2,\qquad \operatorname{ord}_u B>3
\]
(respectively $\operatorname{ord}_u A\geq2$ and $\operatorname{ord}_u B\geq3$), where $\operatorname{ord}_u 0=+\infty$.
The strictly polystable pairs are represented by \cite[\S2.2]{HeckmanLooijenga}
\[
 (aQ^2,bQ^3),\qquad Q=xy,\qquad [a:b]\in L=\PP(2,3)\simeq\PP^1.
\]
The curve $L$ is parametrised by the $J$-invariant \cite[Theorem~8.3 and the following remark]{Miranda}
\[
 J=\frac{4a^3}{4a^3+27b^2}.
\]
The point $p$ of the introduction corresponds to $J=\infty$, for which we may take $(a,b)=(-1/3,2/27)$.

\begin{lemma}\label{normal}
Let $T$ be the diagonal torus in $\mathrm{PGL}_2$ and $\sigma=(w,-1)\in G$, where $w$ exchanges $x$ and $y$.
Then
\[
 \operatorname{Stab}_G(aQ^2,bQ^3)=(T\rtimes\langle\sigma\rangle)\times\mu_d,\qquad
 d=\begin{cases}1&ab\ne0,\\2&b=0,\\3&a=0.\end{cases}
\]
The normal representation to the orbit has $T$-weights
\[
 0,\quad\pm1,\quad\pm2,\quad\pm2,\quad\pm3.
\]
The involution $\sigma$ exchanges the positive and negative weight spaces $U_+$ and $U_-$.
\end{lemma}
\begin{proof}
Any element of the stabiliser preserves the unordered pair of roots of $Q$.
The torus $T$ fixes $Q^k$, and the scalar $-1$ in $\sigma$ cancels the determinant twist.
The remaining scalars satisfy $\lambda^2a=a$ and $\lambda^3b=b$, giving $\mu_d$.

Under $t\mapsto[\operatorname{diag}(t,1)]$ the monomial $x^iy^{2k-i}$ has weight $i-k$.
The tangent space to the orbit has weights $0,\pm1$.
Subtracting these from the weights of $S_4\oplus S_6$ gives the result, since $\sigma$ inverts $T$.
\end{proof}

\subsection{The Kirwan calculation}
Write $P_j=1+q+\cdots+q^j$ and put $V=S_4\oplus S_6$.
To apply Kirwan's method we consider the action of $G$ on $X=\PP(\C\oplus V)$ given by
\[
 [u:A:B]\cdot(g,\lambda)=[u:\lambda^2(A\cdot g):\lambda^3(B\cdot g)].
\]
Linearise $\mathcal O_X(1)$ so that invariant sections of degree $m$ have scalar substitution weight $m$.
The semistable locus for the grading torus is given by $u\ne0$ and $(A,B)\ne(0,0)$.
Setting $u=1$ identifies the invariant section ring for this torus with $\C[V]$, graded by weights two and three.
Hence
\[
 X\GIT G=W,\qquad [X^{\mathrm{ss}}/G]\simeq\mathcal W.
\]

The equivariant Euler class of $V$ is a non-zero-divisor in $H^*(BG)=\Q[c_2,z]$, since its leading term in the scalar class $z$ is $2^5 3^7 z^{12}$.
The Gysin sequence gives
\[
 P_G(V\setminus\{0\};q)=\frac{1-q^{12}}{(1-q)(1-q^2)}
 =\frac{P_{11}}{1-q^2}.
\]

To restrict Kirwan's equivariantly perfect stratification \cite[\S\S5 and~8]{Kirwan84} to the punctured cone, use the Euclidean norm on the shifted weights $(0,-1)$ for $u$ and $(a,k-1)$ for a binary weight $a$ in $S_{2k}$.
On the punctured cone each weight polytope contains a segment from $(0,-1)$ to some $(a,k-1)$ and hence meets the open unit ball.
Elsewhere the distance from the origin is at least one.
Thus the punctured cone is an initial union of strata.

An unstable pair has a unique common root of orders at least $(3,4)$.
Taking this root to be $x=0$, we have
\[
 A=a_3x^3y+a_4x^4,\qquad B=b_4x^4y^2+b_5x^5y+b_6x^6.
\]
Let $\rho$ be the least ratio $a/k$ among the nonzero coefficients.
The closest point of the weight polytope to the origin is $\beta=(\rho,-\rho^2)/(1+\rho^2)$.
Indeed it lies on the segment from $(0,-1)$ to a minimising weight and
$\langle\beta,(a,k)\rangle=\rho(a-\rho k)/(1+\rho^2)\ge0$.

For a fixed root we may discard the contractible unipotent radical of its stabiliser and contract the coordinates with $a/k>\rho$.
On the remaining $m$ coordinates the two tori act through powers of one character, so the punctured space has equivariant series $P_{m-1}/(1-q)$ by the Gysin sequence.
Allowing the root to vary gives the following codimensions and contributions.
\begin{center}
\begin{tabular}{cccc}
\toprule
$\rho$ & Coefficients with $a/k=\rho$ & Codimension & Contribution\\
\midrule
$1/3$ & $b_4$ & 6 & $q^6/(1-q)$\\
$1/2$ & $a_3$ & 7 & $q^7/(1-q)$\\
$2/3$ & $b_5$ & 8 & $q^8/(1-q)$\\
$1$ & $a_4,b_6$ & 9 & $q^9(1+q)/(1-q)$\\
\bottomrule
\end{tabular}
\end{center}
Equivariant perfection now gives
\[
 S(q):=P_{\mathcal W}(q)=\frac{P_{11}}{1-q^2}-\frac{q^6P_4}{1-q}.
\]

By Lemma~\ref{normal} the stabiliser of a point with closed orbit in $X^{\mathrm{ss}}$ has dimension at most one.
Since stabiliser dimension increases strictly on the boundary of an orbit, $T$ is, up to conjugacy, the only positive-dimensional connected reductive subgroup of $G$ fixing a semistable point.
Thus Kirwan's construction \cite{Kirwan} requires a single blow-up
$\widetilde\pi:\widetilde X\to X^{\mathrm{ss}}$ along $GZ$, where
\[
 Z=(X^{\mathrm{ss}})^T=\{(aQ^2,bQ^3):(a,b)\ne(0,0)\}.
\]
Writing $E$ for the exceptional divisor, the semistable locus for $\widetilde\pi^*\mathcal O_X(d)\otimes\mathcal O_{\widetilde X}(-E)$ has finite stabilisers for $d\gg0$.
The fibre of $E$ over a point of $Z$ is $\PP(U_+\oplus U_-)$, and a point is $T$-semistable if and only if both components are nonzero.

\begin{lemma}\label{exchangeCells}
Let a torus $T\simeq\G$ act diagonally on $V=V_+\oplus V_0\oplus V_-$ with positive, zero and negative weights respectively, of dimensions $r,m,r$ with $r>0$.
Let a second torus $H\simeq\G$ grade the coordinates with positive weights.
Suppose a linear involution $\sigma$ commutes with $H$, inverts $T$ and exchanges the coordinates of $V_+$ and $V_-$ in matched pairs.
Put $U=(V_+\setminus\{0\})\times V_0\times(V_-\setminus\{0\})$.
The geometric quotient $Z=U/((H\times T)\rtimes\langle\sigma\rangle)$ has compactly supported rational cohomology only in even degrees, with
\[
 P_c(Z;q):=\sum_{k\geq0}\dim H_c^{2k}(Z,\Q)\,q^k
 =q^m\sum_{0\leq i\leq j<r}q^{i+j}.
\]
\end{lemma}
\begin{proof}
Order the two lists of coordinates compatibly with exchange, starting at zero.
Let $i,j$ be the last nonzero positions in the two lists.
The corresponding characters are independent since their grading weights are positive and their $T$-weights have opposite signs.
We may therefore set both coefficients to one, leaving a finite kernel acting linearly on the $i+j$ earlier coordinates and the $m$ neutral coordinates.

Exchange identifies the strata for $(i,j)$ and $(j,i)$.
When $i=j$ it preserves the normalisation and acts linearly there.
Thus each unordered pair gives a stratum isomorphic to a finite linear quotient of $\mathbb A^{m+i+j}$.
Each stratum has the compactly supported rational cohomology of $\mathbb A^{m+i+j}$, since taking a finite quotient amounts to taking invariants in rational cohomology and complex linear automorphisms preserve orientation.

The union of strata with $i+j\leq d$ is closed since the last nonzero positions can only decrease under specialisation.
The result follows by induction on $d$ using the long exact sequence for compactly supported cohomology.
\end{proof}

Let $\pi:K\to W$ be the Kirwan partial desingularisation and put
\[
 F=\PP(U_+\oplus U_-)\GIT T.
\]
Since every $T$-semistable point is stable, $F$ has only finite quotient singularities.
By Lemma~\ref{normal}, the reduced fibre of $\pi$ over $[a:b]\in L$ is
\[
 F/(\langle\sigma\rangle\times\mu_d).
\]
The group $\mu_d$ acts trivially on $H^*(F)$ since it lies in the connected group of linear automorphisms preserving the $T$-weight spaces.
Applying Lemma~\ref{exchangeCells} with the ordinary scalar grading, $r=4$ and $m=0$, we obtain for every fibre over $L$
\[
\begin{aligned}
 B(q)&:=P_{F/\langle\sigma\rangle}(q)
 =\sum_{0\le i\le j\le3}q^{i+j}\\
 &=1+q+2q^2+2q^3+2q^4+q^5+q^6.
\end{aligned}
\]

\begin{theorem}\label{gitIH}
The Poincar\'e polynomial of $K$ and the intersection Poincar\'e polynomial of $W$ are given by
\[
\begin{aligned}
 P_K(q)&=1+2q+4q^2+5q^3+6q^4+5q^5+4q^6+2q^7+q^8,\\
 IP_W(q)&=1+q+2q^2+2q^3+2q^4+2q^5+2q^6+q^7+q^8.
\end{aligned}
\]
Both $H^*(K)$ and $\IH^*(W)$ vanish in odd degrees.
\end{theorem}
\begin{proof}
The normaliser has identity component $T\times\G$.
Its other component is represented by $\sigma$, which fixes $Z$ pointwise and inverts $T$.
Thus only even powers of the generator of $H^2(BT)$ survive, and the centre has equivariant series $P_1/(1-q^2)$.

The normal bundle has rank eight.
The unstable locus in each projectivised normal fibre consists of $\PP(U_+)$ and $\PP(U_-)$, each of codimension four.
Since $\sigma$ exchanges them, only one component contributes after taking invariants.
Kirwan's formula \cite[\S7]{Kirwan}, \cite[\S4.1]{KL} and the projective bundle formula give
\[
\begin{aligned}
 P_K(q)&=S(q)+\frac{P_1(P_7-1)}{1-q^2}-\frac{q^4P_1P_3}{1-q}\\
 &=S(q)+P_1\left(B(q)-\frac1{1-q^2}\right).
\end{aligned}
\]

The blowdown calculation is analogous to that of \cite[\S6.3]{KL}.
The component group of the normaliser acts trivially on $L$ and exchanges $U_+$ and $U_-$.
Since the exceptional fibres have dimension six, the shift in \cite[\S6.2, (1)]{KL} applies to fibre cohomology in degrees at most six.
Writing $b_j=[q^j]B$, we obtain
\[
 IP_W(q)=P_K-P_1\Bigl(\sum_{j=1}^3 b_{j-1}q^j+\sum_{j=4}^6 b_jq^j\Bigr)
 =P_K-P_1(B-1-q^2).
\]
All terms are even. Expanding gives the stated polynomials.
\end{proof}

\begin{corollary}\label{stackseries}
The rational cohomology of $\mathcal W$ vanishes in odd degrees and
\[
 P_{\mathcal W}(q)=IP_W(q)+\frac{q^4}{1-q}.
\]
Kirwan's map $H^*(\mathcal W,\Q)\to\IH^*(W,\Q)$ is an isomorphism in degrees below $8$ and has one-dimensional kernel in each even degree at least $8$.
\end{corollary}
\begin{proof}
The odd cohomology vanishes by equivariant perfection. By the proof of Theorem~\ref{gitIH},
\[
 S-IP_W(q)=(1+q)\left(\frac1{1-q^2}-1-q^2\right)=\frac{q^4}{1-q}.
\]
Kirwan's map is surjective by \cite[Theorem~2.5]{Kirwan86}, with the corrected proof in \cite{Woolf}. The result follows by comparing dimensions.
\end{proof}

\noindent\begin{minipage}{\linewidth}
\textit{Computational example.}
The calculation of Theorem~\ref{gitIH} can be reproduced in \texttt{Kirwan.jl} from the degrees of the binary forms and the weights of the scalar action alone.
The following commands return the coefficients of $P_K(q)$ and $IP_W(q)$, respectively.
\begin{verbatim}
using Kirwan
w = sl2([4,6]; grading=[2,3])
expandq(w.model,8)    # [1,2,4,5,6,5,4,2,1]
expandq(w.ih,8)       # [1,1,2,2,2,2,2,1,1]
\end{verbatim}
\end{minipage}

\section{Crossing the wall at \texorpdfstring{$c=1/3$}{c=1/3}}\label{cone}

Let $M$ denote the K-moduli space of $\Q$-Gorenstein smoothable degree-one del Pezzo surfaces.
Following Odaka--Spotti--Sun \cite[\S5.3]{OSS}, Ascher--DeVleming--Luo--Liu--Zhao \cite[Theorem~1.3]{ADLLZ} give a factorisation
\[
 W\xleftarrow{\ g\ }Y\xrightarrow{\ f\ }M.
\]
In the notation of \cite{ADLLZ}, we have
\[
 W\simeq N^{\rm K}(1/3-\epsilon),\qquad
 Y\simeq N^{\rm K}(1/3+\epsilon),\qquad
 M\simeq N^{\rm K}(1/2)
\]
for $0<\epsilon\ll1$.

The morphism $g$ is an isomorphism away from the point
\[
 p:\quad z^2(z+xy)=0,
\]
corresponding to a double conic and a transverse conic.
The reduced exceptional divisor $D=g^{-1}(p)_{\rm red}$ parametrises sextics with a node at the vertex of $C=\PP(1,1,2)$ \cite[Theorem~4.1(3)]{ADLLZ}.
The morphism $f$ contracts the rational curve parametrising sextics with a separating $A_7$ singularity to a point and is an isomorphism elsewhere.

To identify $D$ as a reduced variety, we recall the VGIT construction of Ascher--DeVleming--Liu \cite[\S6.1]{ADLQ}.
Under the embedding $C\hookrightarrow\PP^3$ given by $|\mathcal O_C(2)|$, sextics on $C$ correspond to cubic sections of the quadric cone.
Consider the projective bundle of cubic sections of quadrics in $\PP^3$
\[
 \rho:\PP(E_3)\longrightarrow\PP^9
\]
with linearisation $\eta+\tau\xi$, where $\eta=\rho^*\mathcal O_{\PP^9}(1)$ and $\xi=\mathcal O_{\PP(E_3)}(1)$.

Take $c=1/3+\epsilon$ with $0<\epsilon\ll1$ rational.
Since $c<(4-\sqrt2)/6$ and
\[
 \frac25<\tau:=\frac{6c}{3c+4}<\frac12,
\]
we may apply \cite[Theorems~1.4(2) and~6.6(2)]{ADLQ}.
All semistable quadrics have rank at least three \cite[Lemma~6.5]{ADLQ}, so the rank-three locus is closed and smooth in the semistable locus.
Over it, sections through the vertex form a relative hyperplane, restricted to the semistable open set.
The $\mathrm{SL}_4$-GIT quotients of these loci are $Y$ and $D$ respectively, with their reduced structures \cite[Definition~7.10 and Proposition~4.3]{ADLLZ}.

\begin{proposition}\label{divisor}
The reduced exceptional divisor is isomorphic to the GIT quotient
\[
 D\simeq\PP(1^2,2^7)\GIT(T_t\rtimes\mu_2)
\]
with respect to the natural linearisation of $\mathcal O(2)$.
The torus $T_t\simeq\G$ acts on the coordinates $A_+,A_-,B_0,\ldots,B_6$ with weights
\[
 (2,-2,-3,-2,-1,0,1,2,3).
\]
The nontrivial element $\sigma\in\mu_2$ exchanges $A_+$ and $A_-$ and sends $B_i$ to $B_{6-i}$.
\end{proposition}
\begin{proof}
Let $H$ denote the semistable relative hyperplane above and $H_C$ its fibre over $C$.
Since $\mathrm{PGL}_4$ acts transitively on the rank-three quadrics with stabiliser $\operatorname{Aut}(C)$, we have
\[
 [H/\mathrm{PGL}_4]\simeq[H_C/\operatorname{Aut}(C)].
\]

A sextic passing through the vertex of $C$ has an equation
\[
 f_2z^2+f_4z+f_6=0.
\]
By \cite[Proposition~4.3]{ADLLZ} the sextic has a node at the vertex, so we may take $f_2=xy$.
Translating $z$ by $h\in S_2$ replaces $f_4$ by $f_4+2xyh$.
Since $S_4=xyS_2\oplus\langle x^4,y^4\rangle$, a unique translation gives the normal form of \cite[Definition~4.6]{ADLLZ}
\[
 xyz^2+(A_+x^4+A_-y^4)z+\sum_{i=0}^6 B_i x^iy^{6-i}=0.
\]
If all nine coefficients vanish, the corresponding complete intersection in $\PP^3$ is
\[
 X_0X_2-X_1^2=X_1X_3^2=0,
\]
where $[X_0:X_1:X_2:X_3]=[x^2:xy:y^2:z]$.
The one-parameter subgroup with substitution weights $(1,1,1,-3)$ gives Hilbert--Mumford weight $2-5\tau<0$, contradicting semistability (cf.~\cite[Lemma~6.5]{ADLQ}).

The remaining coordinate changes preserve the unordered pair of axes.
For $(x,y,z)\mapsto(ux,vy,dz)$ put $\lambda=uv/d$ and $t=u/v$.
Dividing by the coefficient of $xyz^2$ gives
\[
 A_\pm\mapsto\lambda t^{\pm2}A_\pm,\qquad
 B_i\mapsto\lambda^2t^{i-3}B_i.
\]
The homomorphism $(u,v,d)\mapsto(\lambda,t)$ is surjective with kernel the weighted diagonal.
Interchanging $x$ and $y$ fixes $\lambda$ and inverts $t$.
Hence the residual group is
\[
 \G\times(T_t\rtimes\mu_2).
\]
The $\lambda$-grading gives $\PP(1^2,2^7)$.
By \cite[Theorem~4.7]{ADLLZ}, semistability is determined by the $T_t$-action on this space and is unchanged upon adjoining $\sigma$, since $T_t$ has index two in $T_t\rtimes\mu_2$.

The two roots can be ordered and sent to the coordinate axes \'etale locally in families, and the normalising translation varies regularly.
Conversely, any isomorphism between normal forms preserves the unordered pair of roots and has trivial translation part by uniqueness.
Thus, writing $U$ for the semistable locus in the space of normal forms, we obtain
\[
 [H_C/\operatorname{Aut}(C)]\simeq[U/(\G\times(T_t\rtimes\mu_2))].
\]
Taking good moduli spaces gives the result.
\end{proof}

\begin{remark}\label{exchangeRemark}
In the normal forms of \cite[\S5.3]{OSS} and \cite[Definition~4.6]{ADLLZ}, taking the quotient by the connected torus retains an ordering of the two tangent directions.
For example,
\[
 xyz^2+x^4z+y^6,\qquad xyz^2+y^4z+x^6
\]
lie in distinct closed torus orbits but define isomorphic pairs.
Passing to the full group leaves the polystability criterion unchanged but reduces the contribution of the open locus to intersection cohomology from sixteen classes to ten.
\end{remark}

Let $D^\circ\subset D$ be the image of the $T_t$-stable locus.
By the Hilbert--Mumford criterion, stability is equivalent to the presence of nonzero coordinates of both positive and negative $t$-weight.
The unique strictly polystable orbit is represented by the $B_3$-axis, giving
\[
 D=D^\circ\sqcup\{e\},\qquad e:\quad xyz^2+(xy)^3=0.
\]

We normalise the intersection complex $\IC_X$ to be constant in degree zero on the smooth locus.
Recall that $X$ is rationally smooth if $\IC_X\simeq\Q_X$.
In particular, varieties with finite quotient singularities are rationally smooth.

\begin{lemma}\label{ambient}
$Y$ is rationally smooth along $D^\circ$, and
$H^k((\IC_Y)_e)=0$ for $k\geq7$.
\end{lemma}
\begin{proof}
We apply Luna's slice theorem \cite{Luna} to the $\mathrm{PGL}_4$-action on the rank-three locus.
Since all rank-three quadrics are projectively equivalent, the normal representation at a polystable pair $(C,R)$ is
\[
 N_R=T_{[R]}|\mathcal O_C(6)|\,/\,T_{[R]}(\operatorname{Aut}(C)\cdot[R]).
\]
Thus $Y$ is \'etale locally isomorphic to $N_R\GIT\operatorname{Aut}(C,R)$.
Along $D^\circ$ two nonzero coordinates of opposite $t$-weights have independent characters, so the stabiliser is finite.

At $e$ the normalisation $B_3=1$ forces $\lambda^2=1$, so the connected stabiliser is $T_t$.
The direction $z^3$ is transverse to the hyperplane of sections through the vertex and is fixed by $T_t$.
By Proposition~\ref{divisor}, the remaining eight directions have weights $\pm(1,2,2,3)$.
Writing $N_e=\C z^3\oplus N'_e$, we obtain
\[
 N_e\GIT T_t\simeq\mathbb A^1\times(N'_e\GIT T_t).
\]
The intersection complex is pulled back from the seven-dimensional second factor, so the support condition gives vanishing in degrees $k\geq7$.
Passing to the finite component group quotient preserves this bound, since the intersection complex of a finite quotient is the invariant summand of the direct image of the intersection complex \cite[\S2.1, (12)--(13)]{dCMsurvey}.
\end{proof}

On $D^\circ$ the two lists
\[
 (A_+,B_4,B_5,B_6),\qquad (A_-,B_2,B_1,B_0)
\]
are both nonzero and $B_3$ is free.
By Lemma~\ref{exchangeCells} with $r=4$ and $m=1$, the odd compactly supported cohomology of $D^\circ$ vanishes and
\begin{equation}\label{open}
 P_c(D^\circ;q)=qB(q).
\end{equation}

\section{Intersection cohomology of K-moduli}\label{sec:K}

\begin{theorem}\label{compact}
Let $B(q)$ be the exceptional fibre polynomial of Section~2. Then
\[
\begin{aligned}
 IP_M(q)&=IP_W(q)+qB(q)\\
 &=1+2q+3q^2+4q^3+4q^4+4q^5+3q^6+2q^7+q^8 .
\end{aligned}
\]
The odd groups vanish.
\end{theorem}
\begin{proof}
Let $h:Y\to Z$ be either $g$ or $f$, with reduced exceptional fibre $F$ over $z\in Z$.
Since $h$ is an isomorphism away from $z$, the decomposition theorem \cite[Theorem~1.6.1]{dCMsurvey} expresses $Rh_*\IC_Y$ as the direct sum of $\IC_Z$ and shifted skyscraper sheaves at $z$.
Since $H^k((\IC_Z)_z)=0$ for $k\geq8$ by the support condition \cite[\S2.1, (12)]{dCMsurvey}, proper base change gives
\begin{equation}\label{point}
 \dim\IH^k(Y)-\dim\IH^k(Z)=\dim\mathbb H^k(F,\IC_Y|_F),\qquad k\geq8.
\end{equation}
The remaining degrees are determined by Poincar\'e duality \cite{KW}.

Consider first $g:Y\to W$.
By Lemma~\ref{ambient}, $\IC_Y|_{D^\circ}\simeq\Q_{D^\circ}$ and the stalk cohomology at $e$ vanishes in degrees $k\geq7$.
The open--closed sequence for $D=D^\circ\sqcup\{e\}$ therefore gives
\[
 \mathbb H^k(D,\IC_Y|_D)\simeq H_c^k(D^\circ,\Q),\qquad k\geq8.
\]
By \eqref{open}, the terms of degree at least four in $qB(q)$ give the upper half of the correction.
Since $qB(q)$ is symmetric about degree four, Poincar\'e duality gives
\[
 IP_Y(q)=IP_W(q)+qB(q).
\]

It remains to consider $f:Y\to M$.
The projectivity of $M$ follows from \cite[Theorem~1.3]{LXZ}.
Let $F$ be the reduced curve contracted by $f$.
By \cite[\S5.3.3]{OSS}, a general point of $F$ represents a curve
\[
 z\bigl(a_1z^2+(x^2+a_2y^2)z+y^4\bigr)=0,
 \qquad a_1\ne0.
\]
This curve avoids the vertex of the cone.
The quartic and sextic obtained by depressing the cubic have no common zero.
Indeed, a common zero would give a triple root of the original cubic in $z$.
Since $z=0$ is always a root, this would force $x^2+a_2y^2$ and $y^4$ to vanish at the same point of $\PP^1$.
Thus the corresponding point of $W$ is stable by the Hilbert--Mumford criterion.
Since the stable locus has only finite quotient singularities and $g$ is an isomorphism away from $D$, the variety $Y$ is rationally smooth along a dense open subset $F^\circ\subset F$.

Put $E=F\setminus F^\circ$.
The open--closed sequence gives
\[
 H_c^k(F^\circ,\Q)
 \longrightarrow
 \mathbb H^k(F,\IC_Y|_F)
 \longrightarrow
 \bigoplus_{x\in E}H^k((\IC_Y)_x).
\]
For $k\geq8$ the first term vanishes since $F^\circ$ is a curve, and the last by the support condition.
Equation~\eqref{point} and duality therefore give $IP_M(q)=IP_Y(q)$.
\end{proof}

\noindent\begin{minipage}{\linewidth}
\textit{Computational example.}
Continuing the example of Section~2, we add the wall-crossing contribution
\[
 qB(q)=\sum_{0\leq i\leq j\leq3}q^{1+i+j}
\]
to recover the intersection Betti numbers of $M$.
\begin{verbatim}
wall = sum(q^(1+i+j) for i in 0:3 for j in i:3)
expandq(w.ih + wall,8)    # [1,2,3,4,4,4,3,2,1]
\end{verbatim}
\end{minipage}

\end{document}